\documentclass[11pt, letterpaper]{article}
\usepackage{amsmath, amsthm}
\usepackage{mathtools}
\usepackage{amssymb} 
\usepackage{hyperref}
\usepackage{geometry}
\newtheorem{theorem}{Theorem}
\newtheorem{lemma}[theorem]{Lemma}
\newtheorem{remark}{Remark}
\newtheorem{question}{Question}

\newcommand{\ba}{\mathbf{a}}
\newcommand{\be}{\mathbf{e}}
\newcommand{\bm}{\mathbf{m}}
\newcommand{\Cb}{\mathbb{C}}
\newcommand{\Nb}{\mathbb{N}}
\newcommand{\Pb}{\mathbb{P}}
\newcommand{\Vb}{\mathbb{V}}
\newcommand{\trdeg}{\operatorname{trdeg}}
\DeclareMathOperator{\RD}{RD}
\newcommand{\mch}{\mathcal{H}}
\newcommand{\ones}[1]{\mathbf{1}_{#1}}
\newcommand{\floor}[1]{\left\lfloor #1 \right\rfloor}
\newcommand{\RU}{\mathrm{Ru}}
\newcommand{\MWH}{\mathrm{M}_{23}}
\newcommand{\MWF}{\mathrm{M}_{24}}

\title{Improved upper bounds on $\mch(6)$ and $\mch(7)$}

\author{Claudio Gómez-Gonzáles\thanks{Supported in part by NSF Grant No.~DMS-2418943.}}
\date{\today}

\begin{document}

\maketitle

\begin{abstract}
We extend the argument of Reichstein and Scavia using the obliteration bounds on special points of intersections by the author, proving that $\RD(n) \leq n - 6$ for $n \geq 16$ and $\RD(n) \leq n - 7$ for $n \geq 22$. We also note that Reichstein--Scavia's bound removes the genericity hypothesis in the author's invariant-theoretic conjecture for the Rudvalis group and establishes $\RD(\RU) \leq 25$ unconditionally, and name other improvements implicit in the literature.
\end{abstract}

\section{Introduction}

Write $\RD(n)$ for the resolvent degree of the general polynomial of degree $n$ over $\Cb$, and let
\begin{align*}
	\mch: \Nb_{\geq 1} & \to \Nb_{\geq 1} \\
	r & \mapsto \min\{n \in \Nb_{\geq 1} : \RD(n) \leq n - r\}
\end{align*}
be the Hamilton function. Classical formulas in radicals and Bring give $\mch(r) = r + 1$ for $2 \leq r \leq 4$, and Hilbert--Dixmier's argument establishes $\mch(5) \leq 9$. Prior to \cite{RS26}, all asymptotic upper bounds on $\mch(r)$ grew super-factorially in $r$, e.g., Sutherland's $\mch(2d^2+7d+6) \leq \frac{(2d^2+7d+5)!}{d!}$ for all $d \geq 4$ \cite{Sut21}. In particular, the best known bounds for $r = 6, 7$ were $\mch(6) \leq 21$ \cite{Heb21,Sut21} and $\mch(7) \leq 74$ \cite{GG26}.

Recently, Reichstein--Scavia \cite{RS26} proved the first power-law savings:
\begin{equation}\tag{$\star$}\label{eq:RS}
	\RD(n) \leq n - 2 - \floor{\sqrt{n - 2}} \qquad \text{for all } n \geq 5, 
\end{equation}
which yields the quadratic upper bound $\mch(r) \leq (r - 2)^2 + 2$ for all $r \geq 4$. Their improved estimates for $r=6, 7$ are $\mch(6) \leq 18$ and $\mch(7) \leq 27$. As noted in \cite{RS26}, the complete intersection $X_{n,r-1} \subset \Pb^{n-1}$ cut out by the first $r - 1$ elementary symmetric polynomials is Fano when $n \geq \binom{r}{2} + 1$. They pose:

\begin{question}[Fano bound, \cite{RS26}]
Does the bound $\mch(r) \leq \binom{r}{2} + 1$ hold for all $r \geq 4$?
\end{question}

In this note, we observe that combining the extremal counterexample approach of \cite{RS26} with the obliteration bounds of \cite{GG26} establishes this Fano bound for $r = 6$ and $r = 7$.

\begin{theorem}\label{thm:main}
\begin{enumerate}
    \item\label{i:hamilton-6} $\RD(n) \leq n - 6$ for all $n \geq 16$; in particular, $\mch(6) \leq \binom{6}{2} + 1 = 16$.
    \item\label{i:hamilton-7} $\RD(n) \leq n - 7$ for all $n \geq 22$; in particular, $\mch(7) \leq \binom{7}{2} + 1 = 22$.
\end{enumerate}
\end{theorem}

Our improvement is based on the observation that, in the proof of \cite[Theorem~1.2]{RS26}, the $k = r - 1$ case holds for the Fano threshold $n \geq \binom{r}{2} + 1$, while small $k$ (when $k^2 - k \leq n - r$) are addressed via truncated Tschirnhaus transformations. Only the intermediate values $k \leq r - 2$ remain; for these, a special point on an intersection of $k$ hypersurfaces (rather than $r - 1$, as in \cite{GG26}) suffices.

\section{Proof of new bounds}

For a field $K/\Cb$ and $\ell \in \Nb_{\geq 1}$, we say that $K$ is \emph{closed at level $\ell$} if $K^{(\ell)} = K$ \cite[Definition~6.1]{Rei25}. By \cite[Proposition~8.1(b)]{Rei25}, $\RD(n) \leq \ell$ if and only if every monic polynomial of degree $n$ over every field $K/\Cb$ closed at level $\ell$ splits over $K$. Moreover, if $K$ is closed at level $\ell$ and $\Cb \subset E \subset K$ is a subfield with $\trdeg_{\Cb} E \leq \ell$, then $\overline{E} \subset K$ \cite[Remark~2.1]{RS26}.

Recall from \cite[Definition~10]{GG26} that, for a tuple of non-negative integers $\bm = (m_1, \dots, m_e)$ (a \emph{type}) and level $\ell \geq \RD(e)$, the integer $f_0^\ell(\bm)$ satisfies the following: for every $N \geq f_0^\ell(\bm)$, every field $K/\Cb$ closed at level $\ell$, and every intersection $X \subseteq \Pb_K^N$ cut out by $m_d$ homogeneous forms of degree $d$ for $1 \leq d \leq e$, we have $X(K) \neq \emptyset$. For convenience, we write $\be_d$ for the type corresponding to a single hypersurface of degree $d$ and $\ones{e} \coloneqq \be_1 + \cdots + \be_e$ for the type given by one form in each degree up through $e$. The function $f_0^\ell$ enjoys various properties described in \cite[Section~3]{GG26}, namely:
\begin{itemize}
\item For any $a \in \Nb_{\geq 1}$, we have $f^\ell_0(\bm+a\be_1) = a + f^\ell_0(\bm)$. \cite[Lemma~25]{GG26}
\item For fixed $\bm$, $f_0^\ell(\bm)$ is weakly decreasing in $\ell$. \cite[Lemma~27(b)]{GG26}
\item Define $\bm^1 \in \Nb^e$ by $(\bm^1)_d \coloneqq \sum_{i=d}^e m_i$ ($1 \leq d \leq e$) and set $\bm^{j+1} \coloneqq (\bm^j)^1$ \cite[Definition~7]{GG26}. Then, for any $\mathbf{0} \leq \ba = (a_1,\dots,a_e) \leq \bm$ entrywise with $|\ba| \coloneqq \sum_{i=1}^e a_i$ and $\RD(2^{a_2} \cdots e^{a_e}) \leq \ell$, 
\[
	f^\ell_0(\bm) \leq f^\ell_0\left( (\bm-\ba)^{|\ba|} \right) + |\ba| \qquad \text{\cite[Corollary~34]{GG26}}.
\]
We refer to this inequality as \emph{obliteration (of degree $2^{a_2} \cdots e^{a_e}$) by $\ba$}. In particular, whenever $\RD(2^{m_2} \cdots e^{m_e}) \leq \ell$, we have $f^\ell_0(\bm) = |\bm|$.
\end{itemize}

\begin{lemma}\label{lem:RD_criterion}
Let $r \geq 5$ and $n \geq \binom{r}{2} + 1$. Suppose that
\begin{enumerate}
    \item\label{i:lower-sweep} $\RD(m) \leq n-r$ for all $1 \leq m < n$, and;
    \item\label{i:obliterate} For every $1 \leq k \leq r-2$ such that $k^2 - k > n-r$, we have $f_0^{n-r}(\ones{k}) \leq n - 1$.
\end{enumerate}
Then $\RD(n) \leq n-r$.
\end{lemma}
\begin{proof}
By \cite[Proposition~8.1(b)]{Rei25}, it suffices to show that if $K/\Cb$ is closed at level $n-r$, then every monic $f(X) \in K[X]$ of degree $n$ splits over $K$. Moreover, by \ref{i:lower-sweep}, every polynomial of degree at most $n-1$ splits over $K$. Following Reichstein--Scavia, we assume towards a contradiction that the set of monic degree $n$ polynomials over $K$ which do \emph{not} split over $K$ is non-empty, and choose
\[
	f(X) = X^n + c_k X^{n-k} + \cdots + c_n \in K[X]
\]
with $c_k \neq 0$ and $k$ maximal. Note that $f$ is irreducible, since polynomials of degree less than $n$ split over $K$. Moreover, since $K$ is closed under radicals we can normalize so that $c_k = 1$, and also we must have $1 \leq k < r$. Indeed, $k \geq r$ would mean that $f$ is defined over $\Cb(c_{k+1},\dots,c_n)$, which has transcendence degree over $\Cb$ at most $n-k \leq n-r$; by \cite[Remark~2.1]{RS26}, such an $f$ splits over $K$.

Next, writing $x_1, \dots, x_n \in \overline{K}$ for the roots of $f$, we consider a Tschirnhaus transformation
\[ 
	T(X) \coloneqq w_0 + w_1 X + \cdots + w_s X^s
\]
of degree $s \leq n-1$. This yields the transformed polynomial
\[
	\prod_{i=1}^n \left(Y - T(x_i)\right) = Y^n + b_1 Y^{n-1} + \cdots + b_n \in K[w_0,\dots,w_s][Y],
\]
where each $b_i \in K[w_0,\dots,w_s]$ is homogeneous of degree $i$. As observed in \cite[Claim~3.1]{RS26}, the forms $b_1,\dots,b_k$ cannot admit a nontrivial common zero over $K$ without violating the maximality of $k$.

Now, we know that $n+k-r < n$. Consider the subfield $E \coloneqq \Cb(c_{k+1}, \dots, c_{n+k-r})$, which satisfies $\trdeg_{\Cb}(E) \leq n-r$ and thus $\overline{E} \subseteq K$ by \cite[Remark~2.1]{RS26}. By the fundamental theorem of symmetric polynomials, the coefficients of $b_i$ as polynomials in $w_0,\dots,w_s$ are $\Cb$-linear combinations of monomials $c_{k+1}^{e_{k+1}}\cdots c_n^{e_n}$ where $\sum_{j=k+1}^n j e_j \leq si$. We consider three cases partitioning $1 \leq k \leq r-1$, each of which results in a contradiction by way of obtaining a $K$-point of $\Vb(b_1,\dots,b_k) \subset \Pb^s$:

\medskip
\noindent\textbf{Case 1: $k \leq r - 2$ and $k^2 - k \leq n - r$.}
Noting that $k < r \leq n-1$, we take $s \coloneqq k$. For every $1 \leq i \leq k$, each monomial $c_{k+1}^{e_{k+1}}\cdots c_n^{e_n}$ appearing in $b_i$ satisfies
\[
	\sum_{j=k+1}^n j e_j \leq ki \leq k^2 \leq n + k - r.
\]
In particular, we must have $e_j = 0$ whenever $j > n + k - r$, so every coefficient of $b_i$ lies in $E$. Thus $b_1,\dots,b_k \in E[w_0,\dots,w_k]$ are $k$ homogeneous forms of positive degrees in $k+1$ variables, which means $\Vb(b_1,\dots,b_k) \subseteq \Pb_E^k$ has a point over $\overline{E} \subseteq K$, which is the desired contradiction.

\medskip
\noindent\textbf{Case 2: $k \leq r - 2$ and $k^2 - k > n - r$.}
Now we set $s \coloneqq n - 1$ and use that $f_0^{n-r}(\ones{k}) \leq n - 1$. Because $K$ is closed at level $n - r$, every intersection of type $\ones{k}$ in $\Pb^{n-1}_K$---in particular, $\Vb(b_1,\dots,b_k)$---admits a $K$-point, again giving a contradiction.

\medskip
\noindent\textbf{Case 3: $k = r - 1$.}
We take $s \coloneqq n - 1$. We have $n + k - r = n - 1$ and $E = \Cb(c_r,\dots,c_{n-1})$, so $E$ contains every coefficient of $f$ except $c_n$. For each $1 \leq i \leq r - 1$, the bound $\sum_{j=r}^n j e_j \leq (n-1)i$ means that $n e_n \leq (n-1)i < ni$, and hence $e_n \leq i - 1$. Collecting powers of $c_n$, we write
\[
	b_i = \sum_{d=0}^{i-1} c_n^d b_{i,d},
\]
where each $b_{i,d} \in E[w_0,\dots,w_{n-1}]$ is homogeneous of degree $i$. There are $\binom{r}{2}$ forms $b_{i,d}$ of positive degree in the $n$ variables $w_0,\dots,w_{n-1}$ over $E$. Since $n > \binom{r}{2}$ by assumption, the locus
\[
	\Vb\left( b_{i,d} \mid 1 \leq i \leq r-1 \text{ and } 0 \leq d \leq i-1 \right) \subseteq \Pb^{n-1}_E
\]
has a point over $\overline{E} \subseteq K$, a contradiction.
\end{proof}

We now deduce Theorem~\ref{thm:main} by evaluating $f_0^{n-r}(\ones{k})$ using Sylvester's obliteration algorithm, i.e., \cite[Lemma~25 and Corollary~34]{GG26}.

\begin{proof}[Proof of Theorem~\ref{thm:main}]
For \ref{i:hamilton-6}, the bound \eqref{eq:RS} of Reichstein--Scavia gives $\RD(n) \leq n-6$ for all $n \geq 18$, so we will consider the $n = 16$ and $n = 17$ cases. Note that Hypothesis~\ref{i:lower-sweep} of Lemma \ref{lem:RD_criterion} is satisfied due to \eqref{eq:RS}; we need only verify Hypothesis~\ref{i:obliterate}.

For $n=16$, the only $k \leq 4$ with $k^2 - k > 10$ is $k = 4$. We know $\RD(12) \leq 7$ (recall, e.g., Hilbert's sketch that $\mch(5) \leq 9$) and $\RD(2) = 1$, by which we apply the obliteration algorithm:
\[
	f_0^{10}(\ones{4}) = 1 + f_0^{10}(0,1,1,1) \leq 1 + f_0^{10}\bigl((0,1)^2\bigr) + 2 = 3 + f_0^{10}(2,1) = 5 + f_0^{10}(0,1) = 6 \leq 15.
\]
For $n = 17$, $k = 4$ is again the only value to consider. Monotonicity in the level \cite[Lemma~27(b)]{GG26} gives $f_0^{11}(\ones{4}) \leq f_0^{10}(\ones{4}) \leq 6 \leq 16$. Lemma~\ref{lem:RD_criterion} yields $\RD(16) \leq 10$ and $\RD(17) \leq 11$.

\medskip
Next, for \ref{i:hamilton-7}, we have $\RD(n) \leq n - 7$ for all $n \geq 27$ by \eqref{eq:RS}, so we consider $22 \leq n \leq 26$ via Lemma~\ref{lem:RD_criterion} with $r = 7$. Again, Hypothesis~\ref{i:lower-sweep} is satisfied by Reichstein--Scavia's bound. For Hypothesis~\ref{i:obliterate}, the only integer $k \leq 5$ with $k^2 - k > n-7$ is $k = 5$.

By \eqref{eq:RS}, we have $\RD(20) \leq 14$ (the classical bound $\RD(20) \leq 15 \leq n-7$ would also suffice), and we have $\RD(3) = 1$ and $\RD(8) \leq 4$. Applying successive obliterations by the types $(0,0,0,1,1)$, $(0,0,1)$, and $(0,3)$ (of respective degrees $4 \cdot 5 = 20$, $3$, and $2^3 = 8$), we compute
\[ 
	f_0^{n-7}(\ones{5}) = 1 + f_0^{n-7}(0,1,1,1,1) \leq 8 + f_0^{n-7}(0,3,1) \leq 12 + f_0^{n-7}(0,3) \leq 12 + 3 \leq n - 1.
\]
Hence Lemma~\ref{lem:RD_criterion} yields $\RD(n) \leq n - 7$ for every $22 \leq n \leq 26$.
\end{proof}

\begin{remark}
For $r = 8$, the Fano threshold is $\binom{8}{2} + 1 = 29$ whereas \eqref{eq:RS} gives $\mch(8) \leq 38$, and the only value to check towards Lemma~\ref{lem:RD_criterion}\ref{i:obliterate} is $k = 6$. However, even at $n = 37$, obliteration via the greedy strategy of \cite{GG26} yields $f_0^{29}(\ones{6}) \leq 78$. Improving $\mch(r)$ for $r \geq 8$ appears to require additional structure of the forms $b_1, \dots, b_k$ beyond their degrees, or sharper bounds on $f_0^\ell(\ones{k})$.
\end{remark}

The numerical hypotheses of Lemma~\ref{lem:RD_criterion} and both chains of obliterations in the proof of Theorem~\ref{thm:main} are checked by the script \texttt{verify/verify\_hamilton\_6\_7.py} in \cite{GGrepo}.

\section{Other consequences}

We conclude by naming some corollaries of \eqref{eq:RS} and Theorem~\ref{thm:main} which are implicit in the literature on the resolvent degree of finite groups. As tabulated in \cite[Appendix~A]{GSW24} and \cite[Table~2]{GG26}, the Schur cover $2.\RU$ admits an irreducible $28$-dimensional complex representation $V$ whose Molien series begins $1 + t^4 + 2t^8 + 6t^{12} + \cdots$, while the minimal faithful permutation representation of $\RU$ has degree $\mu(\RU) = 4060$. Let $f_4$ be a nonzero $2.\RU$-invariant form of degree $4$, and choose a $2.\RU$-invariant form $f_8$ of degree $8$ outside of $\langle f_4^2 \rangle$. Because $2.\RU$ is quasisimple with $4 < \mu(\RU)$, it preserves each irreducible factor of $f_4$ up to scaling; moreover, as $2.\RU$ is perfect, each such factor is $2.\RU$-invariant. Hence $f_4$ is irreducible and $f_4 \nmid f_8$, and since $4 \cdot 8 = 32 < \mu(\RU)$ and \eqref{eq:RS} give $\RD(32) \leq 25$, the criterion of \cite[Theorem~4.7]{GSW24} yields $\RD(\RU) \leq 25$ (as conjectured in \cite{GG26}). Lastly, the bounds on the Mathieu groups $\MWH$ and $\MWF$ established via \cite[Lemma~3.13]{FW19} are improved due to the additional savings in this note: $\RD(\MWH) \leq 16$ and $\RD(\MWF) \leq 17$.


\begin{thebibliography}{9}

\small
\bibitem{FW19}
B. Farb and J. Wolfson, \emph{Resolvent degree, {H}ilbert's 13th problem and geometry,} Enseign. Math., \textbf{65} (2019), 303--376.

\bibitem{GG26}
C.~G\'omez-Gonz\'ales, \emph{Special points on intersections of hypersurfaces}, Transform. Groups, to appear; \href{https://arxiv.org/abs/2510.10272}{arXiv:2510.10272}.

\bibitem{GGrepo}
C.~G\'omez-Gonz\'ales et al., \emph{Resolvent degree of finite groups}, GitHub repository, \url{https://github.com/claudiojacobo/resolvent-degree}.

\bibitem{GSW24}
C.~G\'omez-Gonz\'ales, A.~J.~Sutherland, and J.~Wolfson, \emph{Generalized versality, special points, and resolvent degree for the sporadic groups}, J. Algebra \textbf{647} (2024), 758--793.

\bibitem{Heb21}
C.~Heberle, \emph{Removal of $5$ terms from a degree $21$ polynomial}, preprint, \href{https://arxiv.org/abs/2112.08586}{arXiv:2112.08586}, 2021.

\bibitem{Rei25}
Z.~Reichstein, \emph{Hilbert's 13th problem for algebraic groups}, Enseign. Math. \textbf{71} (2025), 139--192.

\bibitem{RS26}
Z.~Reichstein and F.~Scavia, \emph{The resolvent degree of the general polynomial of degree $n$ is at most $n - \sqrt{n}$}, preprint, \href{https://arxiv.org/abs/2612.01424}{arXiv:2612.01424}, 2026.

\bibitem{Sut21}
A.~J.~Sutherland, \emph{Upper bounds on resolvent degree and its growth rate}, preprint, \href{https://arxiv.org/abs/2107.08139}{arXiv:2107.08139}, 2021.

\end{thebibliography}
\end{document}